# MODICA AND FAZLY–WEI–XU ESTIMATES FOR FOURTH-ORDER HÉNON–LIOUVILLE EQUATIONS IN $\mathbf{R}^4$

QUỐC ANH NGÔ AND TRUNG NGUYEN

Abstract. We investigate pointwise estimates for entire solutions of fourth-order Liouville-type equations, with particular emphasis on the Hénon–Liouville equation

$$\Delta^2 u = |x|^\sigma e^{4u} \quad \text{in } \mathbf{R}^4.$$

For $\sigma \geq 0$, we establish a Modica-type estimate

$$-\Delta u > \frac{1}{\sqrt{2}} |x|^{\sigma/2} e^{2u} \quad \text{in } \mathbf{R}^4$$

for every entire $C^4$ solution, without any stability, boundedness, or integrability assumptions. We show, however, that no Fazly–Wei–Xu type estimate involving a positive gradient term holds for all entire solutions, even with finite mass. We further show that, among solutions with finite mass, the validity of any pointwise estimate with a positive gradient term forces normality. We then establish Fazly–Wei–Xu type estimates for normal solutions to the more general equation $\Delta^2 u = K(x)e^{4u}$ in $\mathbf{R}^4$ under a superharmonicity condition on a negative power of $K$. This result is obtained through a Bernstein-type argument and yields, in the Hénon–Liouville case, the following

$$-\Delta u \geq \frac{4}{4+\sigma} |\nabla u|^2 + \sqrt{\frac{4+\sigma}{2(3+\sigma)}} |x|^{\sigma/2} e^{2u} \quad \text{in } \mathbf{R}^4.$$

with the sharp gradient coefficient.

## 1. Introduction

Pointwise estimates of Modica type originate from the seminal work of Modica [**Mod85**], who proved that bounded entire solutions of

$$\Delta u = F'(u) \quad \text{in } \mathbf{R}^n,$$

where $F$ is nonnegative, satisfy the following gradient bound

$$|\nabla u|^2 \leq 2F(u) \quad \text{in } \mathbf{R}^n.$$

Such estimates have become an important tool in the study of second-order elliptic equations. Although a general analogue for fourth-order equations is not available, several interesting pointwise estimates have been established for specific models. In particular, consider the fourth-order Lane–Emden equation

$$\Delta^2 u = u^p \quad \text{in } \mathbf{R}^n$$

with $n \geq 5$ and $p > 1$, Wei and Xu proved in [**WX99**, Theorem 3.1] that $-\Delta u \geq 0$ for positive entire solutions. Setting $v = -\Delta u$, we may regard this equation as the special case $q = 1$ of the Lane–Emden system

$$\begin{cases} -\Delta u = v^q, \\ -\Delta v = u^p, \end{cases}$$

in $\mathbf{R}^n$. An application of Souplet's pointwise estimate in [**Sou09**] for this system then yields

$$-\Delta u \geq \sqrt{\frac{2}{p+1}} \, u^{\frac{p+1}{2}} \quad \text{in } \mathbf{R}^n.$$

This may be viewed as a fourth-order counterpart of Modica's estimate, in which the negative Laplacian is controlled pointwise by the nonlinear term. In [**FWX15**], Fazly, Wei and Xu subsequently extended this type of estimate to the fourth-order supercritical Hénon equation

$$\Delta^2 u = |x|^\sigma u^p \quad \text{in } \mathbf{R}^n \tag{1.1}$$

and obtained the stronger pointwise inequality

$$-\Delta v \geq \frac{2}{n-4} \frac{|\nabla v|^2}{v} + \sqrt{\frac{2}{p+1-\frac{8}{n(n-4)}}} |x|^{\frac{\sigma}{2}} v^{\frac{p+1}{2}} \quad \text{in } \mathbf{R}^n, \tag{1.2}$$

for positive bounded solutions $v$ to (1.1) under suitable assumptions on $p$ and $\sigma$. More recently, we reproved (1.2) by using a different approach based on the Bernstein technique. In particular, in [**NN26a**] we established the same inequality for positive $C^4$-solutions to (1.1) in $\mathbf{R}^n$, with $n \geq 5$, $\sigma \geq 0$, and $p \geq (n+4+2\sigma)/(n-4)$, including the limiting exponent and without requiring the boundedness of solutions. We also established an analogous estimate for radial solutions in the punctured space $\mathbf{R}^n \setminus \{0\}$, under the condition $p \geq (n+4+\sigma)/(n-4)$ see [**NN26b**]. These results further develop the Fazly–Wei–Xu theory for fourth-order Hénon equations in dimensions $n \geq 5$.

These developments naturally raise the question of whether analogous pointwise estimates can be established in the borderline dimension $n = 4$. To understand the appropriate form of such an estimate, let us first consider the logarithmic change of variables

$$u = \frac{2}{n-4} \log v, \quad v = e^{\frac{n-4}{2} u},$$

where $v > 0$ solves (1.1). Dividing (1.2) by $v$ and using

$$\frac{|\nabla v|^2}{v^2} = \frac{(n-4)^2}{4} |\nabla u|^2, \quad \frac{\Delta v}{v} = \frac{n-4}{2} \Delta u + \frac{(n-4)^2}{4} |\nabla u|^2,$$

we obtain

$$-\Delta u \geq \frac{n-2}{2} |\nabla u|^2 + \frac{2}{n-4} \sqrt{\frac{2}{p+1-\frac{8}{n(n-4)}}} |x|^{\frac{\sigma}{2}} e^{\frac{n-4}{4}(p-1)u}.$$

In particular, the coefficient of $|\nabla u|^2$ approaches 1 as $n$ approaches 4. This explains why the natural four-dimensional analogue involves $|\nabla u|^2$ itself, rather than $|\nabla v|^2/v$ as in (1.2). Indeed, the factor $1/v$ is absorbed by the logarithmic change of variables, and no factor $1/u$ appears in the transformed inequality. Moreover, the coefficient 1 is precisely the one appearing in the scalar curvature formula for the conformal metric $g = e^{2u}|dx|^2$ in dimension four. Thus, the gradient term has a direct geometric significance in the borderline dimension. We emphasize that this observation concerns the gradient structure of the estimate, rather than asserting a direct limit of the entire inequality as $n$ approaches 4.

There is further motivation for considering exponential nonlinearities from the work of Dupaigne, Ghergu, Goubet and Warnault [**DGGW13**]. They proved that stable solutions $U$ to

$$\Delta^2 U = e^U \quad \text{in } \mathbf{R}^n, \quad n \geq 5,$$

satisfy

$$-\Delta U \geq \sqrt{2} e^{U/2}.$$

Under the normalization $U = 4u + \log 4$, this yields

$$-\Delta u \geq \frac{1}{\sqrt{2}} e^{2u}$$

for stable solutions of $\Delta^2 u = e^{4u}$. This can be regarded as a Modica-type estimate for the fourth-order exponential equation.

Motivated by these developments, we consider the following wider class of equations:

$$\Delta^2 u = |x|^\sigma e^{4u} \tag{1.3}$$

in $\mathbf{R}^n$ with $n \geq 3$. We call (1.3) the fourth-order Hénon–Liouville equation. See also [**GHYZ22**] and the references therein. The following theorem is our first result.

**Theorem 1.1** (Modica-type estimate for solutions to Hénon–Liouville equations)**.** *Let $n \geq 3$, $\sigma \geq 0$, and let $u \in C^4(\mathbf{R}^n)$ solve (1.3) in $\mathbf{R}^n$. Then, there holds*

$$-\Delta u > \frac{1}{\sqrt{2}} |x|^{\sigma/2} e^{2u}. \tag{1.4}$$

Theorem 1.1 holds for all $C^4$-solutions to (1.3) in $\mathbf{R}^n$, in every dimensions $n \geq 3$. For $n \leq 2$, it turns out that (1.3) has no solution at all; see Remark 2.4. In the special case $\sigma = 0$, Theorem 1.1 removes the stability assumption and the restriction $n \geq 5$ of [**DGGW13**, Proposition A.1], with the same constant $1/\sqrt{2}$. We suspect that the constant $1/\sqrt{2}$ is not sharp, although we do not know the optimal constant.

Having established the Modica-type estimate (1.4), it is natural to ask whether a stronger Fazly–Wei–Xu type estimate is available for solutions to (1.3) in $\mathbf{R}^4$. More precisely, we ask whether there exists a constant $C > 0$ such that

$$-\Delta u \geq C|\nabla u|^2 + \frac{1}{\sqrt{2}} |x|^{\sigma/2} e^{2u}. \tag{1.5}$$

Here, the coefficient $C$ is left unspecified, since the essential question is whether a positive gradient contribution can be retained. In particular, the geometrically distinguished case $C = 1$ would yield a positive lower bound for the scalar curvature. Indeed, for the conformal metric $g = e^{2u}|dx|^2$, its scalar curvature involves the combination $-\Delta u - |\nabla u|^2$.

However, Proposition 2.5 shows that no such estimate holds for arbitrary $C^4$-solutions to (1.3), even when $\sigma = 0$. Thus, in general, there is no Fazly–Wei–Xu estimate for arbitrary solutions in dimension four. This suggests restricting our attention to a smaller class of solutions. Interestingly, Proposition 2.6 shows that in order to add a gradient term to Modica-type estimates as in (1.5), finite-mass solutions need to be normal, a notion that we are about to describe soon. See also Proposition 2.7.

Let us focus on the following fourth-order weighted equation

$$\Delta^2 u = K e^{4u} \quad \text{in } \mathbf{R}^4 \tag{1.6}$$

for some function $K \geq 0$. We say that $u$ is a *normal solution* to (1.6) if $u \in C^4(\mathbf{R}^4)$ satisfies

$$\int_{\mathbf{R}^4} K e^{4u} dx \in (0, +\infty) \tag{1.7}$$

and $u$ admits the representation

$$u(x) = \frac{1}{8\pi^2} \int_{\mathbf{R}^4} \log \frac{|y|}{|x-y|} K(y) e^{4u(y)} dy + c_0$$

for some constant $c_0 \in \mathbf{R}$. For convenience, let us denote by $\Lambda$ the integral in (1.7), and call it the mass of $u$. We also set

$$\alpha_0 = \frac{\Lambda}{8\pi^2}. \tag{1.8}$$

To state our next result, let us propose the following structural condition for the weight $K$.

(H) if $\alpha < 1$, then $K^{-\alpha/(4(1-\alpha))}$ is superharmonic in $\mathbf{R}^4 \setminus \{0\}$;
if $\alpha = 1$, then $K$ is constant.

Then our next result is as follows.

**Theorem 1.2** (Fazly–Wei–Xu estimate for normal solutions to weighted Liouville equations)**.** *Let $u$ be a normal solution to (1.6), where $K \in C(\mathbf{R}^4) \cap C^2(\mathbf{R}^4 \setminus \{0\})$, $K > 0$ in $\mathbf{R}^4 \setminus \{0\}$, and either $K(0) = 0$ or $K \in C^2(\mathbf{R}^4)$. Let $\alpha \in (0, 1]$ with $\alpha \leq 2/\alpha_0$. Assume further that (H) holds. Then*

$$-\Delta u \geq \alpha |\nabla u|^2 + \sqrt{\frac{2}{4-\alpha}} \sqrt{K} e^{2u} \quad \textit{in } \mathbf{R}^4. \tag{1.9}$$

Now we apply Theorem 1.2 to the power weight $K(x) = |x|^\sigma$. In this case, the normality assumption and the finite-mass condition also determine the parameter $\alpha_0$ through Lemma 3.6. Choosing the endpoint $\alpha = 2/\alpha_0$ then gives a sharp gradient coefficient and an explicit lower-order term, as stated in the following corollary.

**Corollary 1.3** (Fazly–Wei–Xu estimate for normal solutions to Hénon–Liouville equations)**.** *Let $\sigma \geq 0$ and let $u$ be a normal solution to (1.3) in $\mathbf{R}^4$. Then*

$$\Lambda = 4\pi^2(4 + \sigma)$$

*and*

$$-\Delta u \geq \frac{4}{4+\sigma} |\nabla u|^2 + \sqrt{\frac{4+\sigma}{2(3+\sigma)}} |x|^{\sigma/2} e^{2u} \quad \textit{in } \mathbf{R}^4. \tag{1.10}$$

*The coefficient $4/(4+\sigma)$ is optimal. For $\sigma = 0$, equality holds identically for the standard bubbles.*

It is worth noting that the existence of radial normal solutions to (1.3) in $\mathbf{R}^4$ for every $\sigma \geq 0$ follows from the existence theorem of Hyder, Mancini, and Martinazzi in [**HMM21**, Theorem 1.2].

We comment on the coefficient $\beta(\sigma) = \sqrt{(4+\sigma)/(2(3+\sigma))}$ in (1.10). The function $\sigma \mapsto \beta(\sigma)$ is strictly decreasing on $[0, +\infty)$, with $\beta(0) = \sqrt{2/3}$ and $\beta(\sigma) \to 1/\sqrt{2}$ as $\sigma \to +\infty$; in particular $\beta(\sigma) > 1/\sqrt{2}$ for every $\sigma \geq 0$. For $\sigma = 0$ the value $\sqrt{2/3}$ is sharp, since equality holds for the standard bubbles. For $\sigma > 0$ we do not know whether $\beta(\sigma)$ is optimal: determining the best constant for $\beta(\sigma)$ for all normal solutions is left for future research.

Back to Corollary 1.3, it gives us a simple and direct application of Theorem 1.2. The structural condition (H) is not just a rephrasing of the power case $|x|^\sigma$, it actually can be applied to a wider class of weights. For e.g. one can apply Theorem 1.2 to the case $K(x) = (|x|/(1+|x|)^\sigma$ for small $\alpha > 0$. Detail is left for the reader.

Theorem 1.2 provides a refined estimate with an additional gradient term, but requires the structural condition (H) on the weight $K$. We next show that the basic Modica-type estimate remains valid under a weaker condition, namely the subharmonicity of $\log K$. Indeed, for $\alpha < 1$, the superharmonicity of $K^{-\theta}$ in (H) implies

$$\Delta \log K \geq \theta |\nabla \log K|^2 \geq 0.$$

For $\alpha = 1$, the condition that $K$ is constant also implies that $\log K$ is harmonic. Thus, the following result applies to a broader class of weights, at the expense of losing the additional gradient term in (1.9).

**Theorem 1.4** (Modica-type estimate for solutions to weighted Liouville equations)**.** *Let $u$ be a normal solution of* (1.6)*, where $K \in C(\mathbf{R}^4) \cap C^2(\mathbf{R}^4 \setminus \{0\})$, $K > 0$ in $\mathbf{R}^4 \setminus \{0\}$, and either $K(0) = 0$ or $K \in C^2(\mathbf{R}^4)$. Assume that $\log K$ is subharmonic in $\mathbf{R}^4 \setminus \{0\}$. Then*

$$-\Delta u > \frac{1}{\sqrt{2}} \sqrt{K} e^{2u} \quad \text{in } \mathbf{R}^4.$$

For the fourth-order Hénon–Liouville equation, the normality assumption admits several equivalent characterizations; see Proposition 3.7. In particular, among solutions with $\Lambda < +\infty$, normality is equivalent to either

$$\liminf_{|x| \to +\infty} |\Delta u(x)| = 0$$

or the lower growth bound $u(x) \geq -C \log(2 + |x|)$ for some $C > 0$. These characterizations provide convenient criteria for identifying normal solutions in terms of their asymptotic behavior.

The organization of this paper is as follows.

## Contents

## 2. Modica-type estimate in dimension $n \geq 3$: proof of Theorem 1.1

Given $x_0 \in \mathbf{R}^n$, we denote by $\overline{g}(r)$ the spherical mean of $g$ over $\partial B_r(x_0)$, namely

$$\overline{g}(r) = ⨍_{\partial B_r(x_0)} g(x) dS.$$

Sometimes, in order to emphasize the center $x_0$ we write $\overline{g}(x_0, r)$.

### 2.1. **Superharmonic property.**

**Lemma 2.1.** *Every solution $u \in C^4(\mathbf{R}^n)$ of (1.3) in $\mathbf{R}^n$ satisfies $\Delta u < 0$ in $\mathbf{R}^n$.*

*Proof.* We follow the argument in [**LY16**, proof of Theorem 1.1]. By way of contradiction, suppose $\Delta u(x_0) \geq 0$ for some $x_0 \in \mathbf{R}^n$. With spherical means centered at $x_0$, it follows from the equation (1.3) that

$$(r^{n-1}(\Delta \overline{u})')'(r) = r^{n-1} ⨍_{\partial B_r(x_0)} |x|^\sigma e^{4u} dS,$$

which then gives

$$(\Delta \overline{u})'(r) = \frac{1}{|\partial B_r|} \int_{B_r(x_0)} |x|^\sigma e^{4u} dx > 0, \tag{2.1}$$

thanks to $u \in C^4$. So we have

$$\Delta \overline{u}(r) > \Delta \overline{u}(0) \geq 0 \quad \text{for any } r > 0.$$

Set $\delta = \Delta \overline{u}(1) > 0$. From

$$(r^{n-1} \overline{u}')' = r^{n-1} \Delta \overline{u} \geq \delta r^{n-1}$$

on $[1, +\infty)$ we get

$$\overline{u}'(r) \geq \frac{\delta}{2n} r$$

for large $r$, hence there holds $\overline{u} \to +\infty$. For $r \geq |x_0| + 1$ we have $|x| \geq 1$ on $\partial B_r(x_0)$. Keep in mind that $\sigma \geq 0$, hence Jensen's inequality gives

$$\Delta_r^2 \overline{u} = \overline{|x|^\sigma e^{4u}} \geq \overline{e^{4u}} \geq e^{4\overline{u}},$$

where $\Delta_r = \partial_r^2 + (n-1)/r \partial_r$. Put $r = e^t$ we now use the Emden–Fowler transformation

$$w(t) = \overline{u}(e^t).$$

Then, it is not hard to verify that

$$\Delta_r \overline{u} = e^{-2t} \frac{d}{dt} \Big( \frac{d}{dt} + n - 2 \Big) w,$$

and since $\frac{d}{dt}(e^{-2t} h) = e^{-2t} (\frac{d}{dt} - 2) h$, we further have

$$\Delta_r^2 \overline{u} = e^{-4t} P \Big( \frac{d}{dt} \Big) w$$

with

$$P(\frac{d}{dt}) = \frac{d}{dt}\Big(\frac{d}{dt} - 2\Big)\Big(\frac{d}{dt} + n - 2\Big)\Big(\frac{d}{dt} + n - 4\Big).$$

Hence

$$P\Big(\frac{d}{dt}\Big)w \geq e^{4t}e^{4w} \geq e^{4w} \geq w^2 \quad \text{on } [T_0, +\infty),$$

where $T_0 \gg 1$ is chosen in such a way that $w \geq 1$ there. Now we fix some cut-off function $\psi_0 \in C_c^\infty((0,1))$ with $0 \leq \psi_0 \leq 1$ and $\psi_0 \equiv 1$ on $[1/4, 3/4]$. For $L \geq 1$, we let

$$\psi(t) = \psi_0\Big(\frac{t - T_0}{L}\Big)^8.$$

Since $P(0) = 0$, we can write

$$P\Big(-\frac{d}{dt}\Big) = \sum_{j=1}^4 a_j \frac{d^j}{dt^j},$$

for some constants $a_j$. By the choice $\psi(t) = \psi_0\big(\frac{t-T_0}{L}\big)^8$, Leibniz's rule and the bounds $0 \leq \psi_0 \leq 1$ give

$$|\psi^{(j)}(t)| \leq CL^{-j}\psi_0\Big(\frac{t - T_0}{L}\Big)^4 \leq CL^{-1}\psi^{1/2}(t), \quad 1 \leq j \leq 4,$$

where we have used $L \geq 1$. Consequently,

$$\Big|P\Big(-\frac{d}{dt}\Big)\psi(t)\Big| \leq \frac{C}{L}\psi^{1/2}(t).$$

Multiplying the differential inequality $P(D)w \geq w^2$ by $\psi$ and integrating by parts, we obtain

$$\begin{aligned}
\int_{T_0}^{T_0+L} w^2 \psi \, dt &\leq \int_{T_0}^{T_0+L} w P\Big(-\frac{d}{dt}\Big)\psi \, dt \\
&\leq \frac{C}{L} \int_{T_0}^{T_0+L} w \psi^{1/2} dt \\
&\leq \frac{C}{L} \Big(\int_{T_0}^{T_0+L} w^2 \psi \, dt\Big)^{1/2} \Big(\int_{T_0}^{T_0+L} 1 \, dt\Big)^{1/2} \\
&= \frac{C}{L^{1/2}} \Big(\int_{T_0}^{T_0+L} w^2 \psi \, dt\Big)^{1/2}.
\end{aligned}$$

It follows that

$$\int_{T_0}^{T_0+L} w^2 \psi \, dt \leq \frac{C}{L}.$$

On the other hand, since $w \geq 1$ on $[T_0, \infty)$ and $\psi \equiv 1$ on $[T_0 + L/4, T_0 + 3L/4]$, we have

$$\int_{T_0}^{T_0+L} w^2 \psi \, dt \geq \int_{T_0+L/4}^{T_0+3L/4} w^2 \, dt \geq \frac{L}{2}.$$

Letting $L \to +\infty$ yields a contradiction. $\square$

**Lemma 2.2.** *For all $R > 0$, there holds*

$$\int_{B_R} |x|^\sigma e^{4u} \leq C_n(-\Delta u(0))R^{n-2}$$

*for some $C_n > 0$.*

*Proof.* Take spherical means centred at 0 and using the calculation leading to (2.1) we arrive at

$$-(-\Delta \overline{u})'(r) = \frac{1}{|\partial B_r|} \int_{B_r} |x|^\sigma e^{4u} dx.$$

Since $\Delta \overline{u}(2R) < 0$ and the integral $\int_{B_r} |x|^\sigma e^{4u} dx$ is nondecreasing with respect to $r$, we easily obtain

$$\begin{aligned} -\Delta u(0) &\geq \frac{1}{|\mathbb{S}^{n-1}|} \int_0^{2R} \frac{1}{r^{n-1}} \Big( \int_{B_r} |x|^\sigma e^{4u} dx \Big) dr \\ &\geq \frac{1}{|\mathbb{S}^{n-1}|} \Big( \int_R^{2R} r^{1-n} dr \Big) \Big( \int_{B_R} |x|^\sigma e^{4u} dx \Big), \end{aligned}$$

thanks to $\Delta u(0) = \Delta \overline{u}(0)$. From this we obtain the desired estimate with

$$C_n = \frac{(n-2)|\mathbb{S}^{n-1}|}{1 - 2^{2-n}}.$$

This completes the proof. □

**Lemma 2.3.** *Let $c > 0$ and $v = \Delta u + c|x|^{\sigma/2} e^{2u}$. Then, there holds*

$$\Delta v \geq (1 - 2c^2)|x|^\sigma e^{4u} + 2c|x|^{\sigma/2} e^{2u} v$$

*in $\mathbf{R}^n \setminus \{0\}$.*

*Proof.* For $x \neq 0$, tedious calculation shows

$$\Delta(|x|^{\sigma/2} e^{2u}) = e^{2u} \Big[ 4|x|^{\sigma/2} \Big| \nabla u + \frac{\sigma}{4} \frac{x}{|x|^2} \Big|^2 + \frac{\sigma}{2}(n-2)|x|^{\sigma/2-2} \Big] + 2|x|^{\sigma/2} e^{2u} \Delta u.$$

(See also (3.4) below.) From this we obtain

$$\Delta(|x|^{\sigma/2} e^{2u}) \geq 2|x|^{\sigma/2} e^{2u} \Delta u, \tag{2.2}$$

thanks to $\sigma \geq 0$ and $n \geq 3$. Hence

$$\Delta \Big( \Delta u + c|x|^{\sigma/2} e^{2u} \Big) \geq |x|^\sigma e^{4u} + 2c|x|^{\sigma/2} e^{2u} \Delta u.$$

Substituting $\Delta u = v - c|x|^{\sigma/2} e^{2u}$ gives the claim. □

2.2. **Proof of Theorem 1.1.** We are now in position to prove Theorem 1.1. In Lemma 2.3 we take $c = 1/\sqrt{2}$ to get

$$\Delta v \geq \sqrt{2}|x|^{\sigma/2} e^{2u} v \quad \text{in } \mathbf{R}^n \setminus \{0\}.$$

Our aim is to show that $v < 0$ everywhere. First, we show that $v \leq 0$. Observe that the function $v^+$, defined by $\max\{v, 0\}$, is continuous. Applying Kato's inequality to $v^+$ gives

$$\Delta v^+ \geq \mathbf{1}_{\{v>0\}} \Delta v \geq \sqrt{2}|x|^{\sigma/2} e^{2u} v^+ \geq 0 \quad \text{in } \mathcal{D}'(\mathbf{R}^n \setminus \{0\}).$$

Hence, $v^+$ is subharmonic in $\mathbf{R}^n \setminus \{0\}$. Moreover, as $v^+$ is bounded near 0, it is then subharmonic in $\mathbf{R}^n$. By Lemma 2.1, there holds

$$0 \leq v^+ \leq \frac{1}{\sqrt{2}} |x|^{\sigma/2} e^{2u}.$$

Combining Lemma 2.2 with the Cauchy–Schwarz inequality, for $R \geq |x_0|$,

$$v^+(x_0) \leq \frac{1}{\sqrt{2}} \frac{1}{|B_R|} \int_{B_{2R}} |x|^{\sigma/2} e^{2u} \leq \frac{C}{R^n} \Big( \int_{B_{2R}} |x|^\sigma e^{4u} \Big)^{1/2} R^{n/2} \leq \frac{C}{R}$$

for some $C > 0$. Letting $R \to +\infty$ gives $v^+(x_0) \le 0$ proving $v \le 0$ everywhere as claimed. Finally, we show $v < 0$ strictly. Let $\Omega = \mathbf{R}^n \setminus \{0\}$ if $\sigma > 0$ and $\Omega = \mathbf{R}^n$ if $\sigma = 0$. Then, $x_1 \in \Omega$ because for $\sigma > 0$ we have $v(0) = \Delta u(0) < 0$, and for $\sigma = 0$ all functions involved are smooth in $\mathbf{R}^n$. Notice that

$$\left(\Delta - \sqrt{2}|x|^{\sigma/2} e^{2u}\right) v \ge 0 \quad \text{in } \Omega$$

and $v \le 0$ attains its maximum 0 at $x_1 \in \Omega$. By the strong maximum principle $v \equiv 0$ in $\Omega$, and by continuity $v \equiv 0$ in $\mathbf{R}^n$. We have two possible cases

**Case 1.** Suppose $\sigma > 0$. It then follows from $v(0) = \Delta u(0) < 0$, which contradicts $v \equiv 0$.

**Case 2.** Suppose $\sigma = 0$. In this case we obtain from $v \equiv 0$ that $\Delta v \equiv 0$. Then, we compute

$$0 = \Delta v - \sqrt{2} e^{2u} v = \Delta^2 u + \frac{1}{\sqrt{2}} \Delta(e^{2u}) - \sqrt{2} e^{2u} \left(\Delta u + \frac{1}{\sqrt{2}} e^{2u}\right) = 2\sqrt{2} e^{2u} |\nabla u|^2,$$

where we have used $\Delta^2 u = e^{4u}$ and $\Delta(e^{2u}) = 2e^{2u} \Delta u + 4e^{2u} |\nabla u|^2$. From this we obtain $\nabla u \equiv 0$, which is incompatible with (1.3).

This completes the proof of Theorem 1.1. We complete this subsection by the following remark.

*Remark* 2.4. If $n \le 2$, (1.3) in $\mathbf{R}^n$ has no solution. Indeed, Lemma 2.1 holds for every $n \ge 1$ (its proof does not use $n \ge 3$), so $w = -\Delta u$ is a positive superharmonic function on $\mathbf{R}^n$. For $n \le 2$ such functions are constant, so $f = -\Delta w \equiv 0$, which is impossible. This agrees with [**LY16**, Corollary 2.1] for $a = 0$.

### 2.3. **No Fazly–Wei–Xu estimate for** (1.3) **in** $\mathbf{R}^n$.

Having the Modica-type estimate (1.4), namely $-\Delta u > (1/\sqrt{2})|x|^{\sigma/2} e^{2u}$ in $\mathbf{R}^n$, it is natural to ask whether or not there is a Fazly–Wei–Xu estimate for solutions to (1.3) in $\mathbf{R}^n$. The following result shows that, in general, no positive gradient term can be added even in $\mathbf{R}^4$.

**Proposition 2.5.** *For every $\sigma \ge 0$, there exists a radial $C^4$-solution $u$ to* (1.3) *in $\mathbf{R}^4$ such that*

$$\int_{\mathbf{R}^4} |x|^\sigma e^{4u} dx < +\infty$$

*and*

$$\lim_{|x| \to \infty} \left(-\Delta u - C|\nabla u|^2 - \frac{1}{\sqrt{2}} |x|^{\sigma/2} e^{2u}\right) = -\infty$$

*for every $C > 0$.*

*Proof.* Fix $\sigma \ge 0$, we look for a radial solution $u = u(r)$, where $r = |x|$. The following argument is more or less standard. In $\mathbf{R}^4$, we set

$$v(r) = -\Delta u(r) = -u''(r) - \frac{3}{r} u'(r). \tag{2.3}$$

The equation (1.3) in $\mathbf{R}^4$ is then equivalent to

$$(r^3 u')' = -r^3 v, \quad (r^3 v')' = -r^{\sigma+3} e^{4u}.$$

We prescribe the initial conditions

$$u(0) = -A, \quad v(0) = 1, \quad u'(0) = v'(0) = 0,$$

where $A > 0$ will be chosen sufficiently large. Integrating the system, we obtain

$$u(r) = -A - \int_0^r \frac{1}{t^3} \int_0^t s^3 v(s) ds\, dt \tag{2.4}$$

and

$$v(r) = 1 - \int_0^r \frac{1}{t^3} \int_0^t s^{\sigma+3} e^{4u(s)} ds\, dt. \tag{2.5}$$

These integral equations have a unique local solution. In particular, for $r > 0$, we have the following identities

$$u'(r) = -\frac{1}{r^3} \int_0^r s^3 v(s) ds, \quad v'(r) = -\frac{1}{r^3} \int_0^r s^{\sigma+3} e^{4u(s)} ds. \tag{2.6}$$

We claim that, provided $A$ is sufficiently large,

$$\frac{1}{2} < v(r) \leq 1 \tag{2.7}$$

throughout the interval of existence. To prove this, suppose, by contradiction, that $v$ reaches the value $1/2$ at some first radius $R > 0$. Thus $v(r) \geq 1/2$ for $0 \leq r \leq R$. It follows that

$$u'(r) = -\frac{1}{r^3} \int_0^r s^3 v(s) ds \leq -\frac{r}{8},$$

and consequently

$$u(r) \leq -A - \frac{r^2}{16} \quad \text{for } 0 \leq r \leq R.$$

On the other hand, integrating the formula for $v'$ and using Fubini's theorem, we obtain

$$1 - v(r) = \int_0^r \frac{1}{t^3} \int_0^t s^{\sigma+3} e^{4u(s)} ds\, dt = \frac{1}{2} \int_0^r s^{\sigma+1} \Big(1 - \frac{s^2}{r^2}\Big) e^{4u(s)} ds.$$

Therefore, for $0 < r \leq R$,

$$1 - v(r) \leq \frac{1}{2} \int_0^r s^{\sigma+1} e^{4u(s)} ds \leq \frac{e^{-4A}}{2} \int_0^\infty s^{\sigma+1} e^{-s^2/4} ds.$$

Since $\sigma \geq 0$, the last integral is finite. We now choose $A$ sufficiently large so that

$$\frac{e^{-4A}}{2} \int_0^\infty s^{\sigma+1} e^{-s^2/4} ds < \frac{1}{2}.$$

Then $v(r) > 1/2$ for every $0 \leq r \leq R$, contradicting the definition of $R$. This proves (2.7). Since $v'(r) < 0$, we also have $v(r) \leq 1$. Returning to the formula for $u'$, we obtain

$$-\frac{r}{4} \leq u'(r) \leq -\frac{r}{8}.$$

Consequently,

$$-A - \frac{r^2}{8} \leq u(r) \leq -A - \frac{r^2}{16}, \quad \frac{1}{2} < v(r) \leq 1. \tag{2.8}$$

These estimates exclude blow-up at any finite radius. The standard continuation argument for the integral system (2.4)–(2.5) therefore shows that the solution exists for all $r \geq 0$. We briefly verify the regularity at the origin. The integral equations give

$$v(r) = 1 + O(r^{\sigma+2}), \quad u(r) = -A - \frac{r^2}{8} + O(r^{\sigma+4}) \quad \text{as } r \to 0.$$

In particular, the radial function $u$ is $C^1$ across the origin. It follows from the first identity in (2.6) and $v(0) = 1$ that $u'(r)/r \to -1/4$ as $r \to 0$. From this and (2.3) we conclude that $u''(r) \to -1/4$ as $r \to 0$, giving $u \in C^2(\mathbf{R}^4)$. Now making use of the second identity in (2.6) and the continuity of $u$ we obtain $v'(r) = O(r^{\sigma+1})$ near the origin. From this and $\sigma \geq 0$ we get $v \in C^1(\mathbf{R}^4)$. Since $\Delta u = -v$ holds away from the origin, it also holds throughout $\mathbf{R}^4$ by continuity. We next claim that

$$\Delta v = -|x|^\sigma e^{4u} \quad \text{in } \mathcal{D}'(\mathbf{R}^4).$$

Indeed, integrating by parts on $\mathbf{R}^4 \setminus B_\varepsilon$, the boundary terms are bounded by

$$C\varepsilon^3 + C\varepsilon^3 |v'(\varepsilon)| = O(\varepsilon^3) + O(\varepsilon^{\sigma+4}) \to 0,$$

where we have used $v'(\varepsilon) = O(\varepsilon^{\sigma+1})$. Thus, the claim follows. Since $u \in C^2(\mathbf{R}^4)$, the function $|x|^\sigma e^{4u}$ belongs to $C^{0,\gamma}_{\text{loc}}(\mathbf{R}^4)$ for some $\gamma \in (0,1)$. By the interior Schauder estimates, we must have

$$v \in C^{2,\gamma}_{\text{loc}}(\mathbf{R}^4).$$

Applying the same estimates to $\Delta u = -v$, we obtain

$$u \in C^{4,\gamma}_{\text{loc}}(\mathbf{R}^4).$$

In particular, $u \in C^4(\mathbf{R}^4)$. We next determine the behavior at infinity. Since $v$ is decreasing and bounded below by $1/2$, there exists

$$\ell = \lim_{r \to +\infty} v(r) \geq \frac{1}{2}.$$

Using the formula for $u'$, we have

$$\frac{u'(r)}{r} = -\frac{1}{r^4} \int_0^r s^3 v(s) ds \to -\frac{\ell}{4} \quad \text{as } r \to +\infty.$$

It follows from l'Hôpital's rule that

$$u'(r) = -\frac{\ell}{4} r + o(r), \quad u(r) = -\frac{\ell}{8} r^2 + o(r^2).$$

In particular,

$$-\Delta u(r) = v(r) \to \ell, \quad |\nabla u(r)|^2 = \frac{\ell^2}{16} r^2 + o(r^2).$$

Furthermore,

$$r^{\sigma/2} e^{2u(r)} \to 0 \quad \text{as } r \to +\infty.$$

Indeed, this follows immediately from $\ell > 0$ and the quadratic upper bound in (2.8). Finally, for any $C > 0$, we obtain

$$-\Delta u(r) - C|\nabla u(r)|^2 - \frac{1}{\sqrt{2}} r^{\sigma/2} e^{2u(r)} = \ell - \frac{C\ell^2}{16} r^2 + o(r^2) \to -\infty \quad \text{as } r \to +\infty.$$

Thus, the Fazly–Wei–Xu type estimate (1.5) fails for every $C > 0$. Finally, we also note that the constructed solution has finite total curvature. Indeed, by (2.8),

$$\int_{\mathbf{R}^4} |x|^\sigma e^{4u} dx \leq |\mathbb{S}^3| e^{-4A} \int_0^\infty r^{\sigma+3} e^{-r^2/4} dr < +\infty.$$

This completes the proof. $\square$

## 2.4. Normality is necessary for Fazly–Wei–Xu estimates.

The above counterexample highlights the distinction between finite total curvature and normality, which is essential for the validity of Fazly–Wei–Xu type estimate (1.5). Indeed, by the structure theorem of Hyder et. al. in [**HMM21**, Theorem 1.1], every entire solution with finite mass admits a decomposition

$$u(x) = \frac{1}{8\pi^2} \int_{\mathbf{R}^4} \log \frac{1+|y|}{|x-y|} |y|^\sigma e^{4u(y)} dy + p(x)$$

for some quadratic polynomial $p$. See also [**Lin98**]. It is not hard to see that the counterexample constructed in Proposition 2.5 has finite total curvature but is not normal. To see that it is not normal, recall that a normal solution $u$ to (1.3) in $\mathbf{R}^4$ satisfies $u(x) \geq -\alpha_0 \log|x| - C$ for $|x| \geq 1$, see Lemma 3.2 below, whereas (2.8) gives $u(x) \leq -A - |x|^2/16$. Thus, the solution has finite mass and is not normal.

Our next result shows that normality is necessary for Fazly–Wei–Xu estimates.

**Proposition 2.6.** *Let $\sigma \geq 0$ and let $u \in C^4(\mathbf{R}^4)$ solve (1.3) in $\mathbf{R}^4$ with $\Lambda = \int_{\mathbf{R}^4} |x|^\sigma e^{4u} \, dx < +\infty$. Suppose that there is a constant $c > 0$ such that*

$$-\Delta u \geq c|\nabla u|^2 \quad \text{in } \mathbf{R}^4. \tag{2.9}$$

*Then $u$ is normal.*

*Proof.* Write $f = |x|^\sigma e^{4u} \geq 0$, so that $f \in L^\infty_{\text{loc}}(\mathbf{R}^4) \cap L^1(\mathbf{R}^4)$ and $\int_{\mathbf{R}^4} f dx = \Lambda$. By the structure theorem of Hyde et. al. in [**HMM21**, Theorem 1.1], there holds

$$u = V + p, \quad V(x) = \frac{1}{8\pi^2} \int_{\mathbf{R}^4} \log \frac{1+|y|}{|x-y|} f(y) dy,$$

where $p$ is a polynomial of degree at most 2 which is bounded above. In particular $-\Delta p \equiv a$ for a constant $a \geq 0$, and, since $u \in C^4$ and $f \in L^\infty_{\text{loc}}$,

$$-\Delta V(x) = \frac{1}{4\pi^2} \int_{\mathbf{R}^4} \frac{f(y)}{|x-y|^2} \, dy \quad \text{for every } x \in \mathbf{R}^4.$$

Write $p = p_2 + p_1 + p_0$ with $p_j$ homogeneous of degree $j$.

**Step 1.** We now estimate $\int_{B_R} |\nabla u|^2 = O(R^4)$. For every $y \in \mathbf{R}^4$ and $R \geq 1$, we have

$$\int_{B_R} |x-y|^{-2} dx \leq \int_{B_R(0)} |x|^{-2} dx = \pi^2 R^2.$$

See also (3.9) below. Using (2.9) and Tonelli’s theorem,

$$c \int_{B_R} |\nabla u|^2 dx \leq \int_{B_R} (-\Delta u) dx = a|B_R| + \frac{1}{4\pi^2} \int_{\mathbf{R}^4} f(y) \int_{B_R} \frac{dx}{|x-y|^2} dy \leq \frac{a\pi^2}{2} R^4 + \frac{\Lambda}{4} R^2.$$

Hence,

$$\int_{B_R} |\nabla u|^2 \, dx \leq C(aR^4 + \Lambda R^2) = O(R^4).$$

**Step 2.** Now we estimate $\int_{B_R} |V| dx$. Let $R \geq 1$ and $x \in B_R$. If $|y| \geq 2R$, then $|y|/2 \leq |x-y| \leq 3|y|/2$, so $\left|\log \frac{1+|y|}{|x-y|}\right| \leq C$. If $|y| < 2R$, then

$$\left|\log \frac{1+|y|}{|x-y|}\right| \leq \log(1+2R) + \left|\log|x-y|\right|$$

and

$$\int_{B_R} \big|\log|x-y|\big| dx \le \int_{B_{3R}} \big|\log|z|\big| dz \le CR^4 \log(2+R).$$

Therefore,

$$\sup_y \int_{B_R} \Big|\log \frac{1+|y|}{|x-y|}\Big| dx \le CR^4 \log(2+R),$$

and integrating against $f(y)dy$ gives the claim.

**Step 3**. We now prove that $p$ is constant. For $R \ge 1$ define $u_R(x) := R^{-2}u(Rx)$, $x \in B_1$. By Step 1,

$$\int_{B_1} |\nabla u_R|^2 dx = R^{-6} \int_{B_R} |\nabla u|^2 dx = O(R^{-2}) \to 0,$$

so by the Poincaré inequality $\|u_R - \overline{u_R}\|_{L^2(B_1)} \to 0$. On the other hand,

$$u_R(x) = R^{-2}V(Rx) + p_2(x) + R^{-1}p_1(x) + R^{-2}p_0,$$

and by Step 2

$$\int_{B_1} |R^{-2}V(Rx)| dx = R^{-6} \int_{B_R} |V| dx = O\Big(R^{-2}\log(2+R)\Big) \to 0,$$

so $u_R \to p_2$ in $L^1(B_1)$. Consequently, $u_R - \overline{u_R} \to p_2 - \overline{p_2}$ in $L^1(B_1)$, while it tends to 0 in $L^2(B_1) \subset L^1(B_1)$; hence $p_2 \equiv \overline{p_2}$ is constant on $B_1$. Being homogeneous of degree two, $p_2 \equiv 0$. Thus, $p = p_1 + p_0$ is an affine function bounded above on $\mathbf{R}^4$, hence constant.

**Step 4**. We are now in position to complete the proof. Apparently, we have already shown $u = V + \text{const}$. Note that

$$\log \frac{1+|y|}{|x-y|} = \log \frac{|y|}{|x-y|} + \log\Big(1 + \frac{1}{|y|}\Big)$$

and

$$\int_{\mathbf{R}^4} \log\Big(1 + \frac{1}{|y|}\Big) f(y) dy < +\infty.$$

(The integral is finite because near the origin there holds $\log(1 + 1/|y|) \le C + |\log|y||$ and $f$ is locally bounded and at infinity $\log(1 + 1/|y|) \le 1/|y|$ and $f \in L^1$.) Putting the above together, we obtain

$$u(x) = \frac{1}{8\pi^2} \int_{\mathbf{R}^4} \log \frac{|y|}{|x-y|} |y|^\sigma e^{4u(y)} dy + \text{const},$$

that is, $u$ is normal. □

Proposition 2.6 above explains the role of normality in Theorem 1.2. The finite total curvature condition controls the mass of the nonlinear term but does not eliminate the quadratic polynomial part in the representation of the solution. Such a part produces quadratic growth of $|\nabla u|^2$ while $-\Delta u$ remains bounded, preventing any positive gradient contribution in a Fazly–Wei–Xu type estimate (1.5).

Therefore, the normality assumption removes precisely this obstruction, and, together with the structural condition on $K$, allows us to establish the estimate in Theorem 1.2.

Let us just summarize what we have just discussed above as a proposition which provide a new interpretation of normality, in the sense of (1.7), in terms of a pointwise inequality.

**Proposition 2.7.** *Let $\sigma \geq 0$ and let $u \in C^4(\mathbf{R}^4)$ solve (1.3) in $\mathbf{R}^4$. Then, $u$ is normal if, and only if, $\int_{\mathbf{R}^4} |x|^\sigma e^{4u}\, dx < +\infty$ and there is some $c > 0$ such that*

$$-\Delta u \;\geq\; c|\nabla u|^2 \quad \text{in } \mathbf{R}^4.$$

*Proof.* If $u$ is normal, then [**LWX25**, Eq. (4.3)], see also Lemma 3.3 below, gives $-\Delta u > 2/\alpha_0 |\nabla u|^2$ in $\mathbf{R}^4$. The opposite direction follows from Proposition 2.6. $\square$

## 3. Fazly–Wei–Xu type estimate: proof of Theorem 1.2

**3.1. Regularity of solutions to integral equations.** Let us start with the following general result for solutions to integral equations.

**Lemma 3.1.** *Assume that $0 \leq f \in L^\infty_{\text{loc}}(\mathbf{R}^4) \cap L^1(\mathbf{R}^4)$, $f \not\equiv 0$, and $u$ solves the integral equation*

$$u(x) = \frac{1}{8\pi^2} \int_{\mathbf{R}^4} \log \frac{|y|}{|x-y|} f(y) dy + \text{const}. \tag{3.1}$$

*Then, $u \in C^1(\mathbf{R}^4)$, and for every $x \in \mathbf{R}^4$,*

$$\nabla u(x) = -\frac{1}{8\pi^2} \int_{\mathbf{R}^4} \frac{x-y}{|x-y|^2} f(y) dy.$$

*Moreover,*

$$-\Delta u(x) = \frac{1}{4\pi^2} \int_{\mathbf{R}^4} \frac{f(y)}{|x-y|^2} dy.$$

*The second identity holds in the sense of distributions, and pointwise wherever $u \in C^2$. In particular, there holds $-\Delta u > 0$ in $\mathbf{R}^4$ provided $u \in C^2(\mathbf{R}^4)$.*

*Proof.* Recall that $f \in L^1(\mathbf{R}^4)$ and

$$u(x) = \frac{1}{8\pi^2} \int_{\mathbf{R}^4} \log \frac{|y|}{|x-y|} f(y) dy + \text{const}.$$

Fix $R > 0$ and split

$$f = f_1 + f_2, \quad f_1 = f \chi_{B_{2R}}, \quad f_2 = f \chi_{\mathbf{R}^4 \setminus B_{2R}}.$$

Since $f \in L^\infty_{\text{loc}}(\mathbf{R}^4)$, we have $f_1 \in L^\infty(\mathbf{R}^4)$ with compact support, while $f_2 \in L^1(\mathbf{R}^4)$. We first consider the integral involving $f_1$. Choose $\eta_R \in C_c^\infty(\mathbf{R}^4)$ such that

$$\eta_R = 1 \quad \text{on } B_{3R}, \quad \operatorname{supp} \eta_R \subset B_{4R},$$

and set

$$\Psi_R(z) = \eta_R(z) \log |z|.$$

Since $\log |z|$ and $|z|^{-1}$ are locally integrable in $\mathbf{R}^4$, we have $\Psi_R \in W^{1,1}(\mathbf{R}^4)$. For $x \in B_R$, it follows that

$$\int_{B_{2R}} \log \frac{|y|}{|x-y|} f(y) dy = \int_{B_{2R}} \log |y| f(y) dy - (\Psi_R * f_1)(x).$$

By the standard convolution theorem for $W^{1,1}$ kernels and $L^\infty$ functions,

$$\Psi_R * f_1 \in C^1(\mathbf{R}^4), \quad \nabla(\Psi_R * f_1) = (\nabla \Psi_R) * f_1.$$

For completeness, this differentiation can be justified using the convergence of difference quotients

$$\frac{\Psi_R(\cdot + he_i) - \Psi_R}{h} \to \partial_i \Psi_R \quad \text{in } L^1(\mathbf{R}^4)$$

as $h \to 0$. Indeed, this convergence follows from $\Psi_R \in W^{1,1}(\mathbf{R}^4)$ and the continuity of translations in $L^1(\mathbf{R}^4)$. Consequently,

$$\begin{aligned}
&\left| \frac{(\Psi_R * f_1)(x + he_i) - (\Psi_R * f_1)(x)}{h} - \big((\partial_i \Psi_R) * f_1\big)(x) \right| \\
&\quad \leq \|f_1\|_{L^\infty} \left\| \frac{\Psi_R(\cdot + he_i) - \Psi_R}{h} - \partial_i \Psi_R \right\|_{L^1} \to 0.
\end{aligned}$$

The continuity of the resulting derivatives follows again from the continuity of translations in $L^1$. Since $\eta_R = 1$ on $B_{3R}$, we obtain, for $x \in B_R$,

$$\nabla(\Psi_R * f_1)(x) = \int_{B_{2R}} \frac{x - y}{|x - y|^2} f(y) dy.$$

Next, consider the integral involving $f_2$. For $x \in B_R$ and $|y| \geq 2R$, we have $|x - y| \geq R$. Thus the function $\log(|y|/|x - y|)$ is smooth in $x$ on this region, and

$$\nabla_x \log \frac{|y|}{|x - y|} = -\frac{x - y}{|x - y|^2}, \quad \left| \nabla_x \log \frac{|y|}{|x - y|} \right| \leq \frac{1}{R}.$$

The same bound, up to a fixed constant, holds for the difference quotients with respect to $x$ in a neighbourhood contained in $B_R$. Since $f \in L^1(\mathbf{R}^4)$, the dominated convergence theorem justifies differentiation under the integral sign and also yields continuity of the resulting derivatives. Hence

$$\nabla_x \int_{\mathbf{R}^4 \setminus B_{2R}} \log \frac{|y|}{|x - y|} f(y) dy = -\int_{\mathbf{R}^4 \setminus B_{2R}} \frac{x - y}{|x - y|^2} f(y) dy.$$

Combining the two parts, we conclude that $u \in C^1(B_R)$ and

$$\nabla u(x) = -\frac{1}{8\pi^2} \int_{\mathbf{R}^4} \frac{x - y}{|x - y|^2} f(y) dy.$$

Since $R > 0$ is arbitrary, the first assertion follows. To prove the second identity, we use the distributional identity

$$\operatorname{div}\left( \frac{z}{|z|^2} \right) = \frac{2}{|z|^2} \quad \text{in } \mathcal{D}'(\mathbf{R}^4).$$

Indeed, this follows by integration by parts on $\mathbf{R}^4 \setminus B_\varepsilon$ and letting $\varepsilon \to 0$; the boundary term is $O(\varepsilon^2)$ and therefore vanishes. Now, for any $\varphi \in C_c^\infty(\mathbf{R}^4)$, the gradient formula and Fubini's theorem give

$$\begin{aligned}
\langle -\Delta u, \varphi \rangle &= \int_{\mathbf{R}^4} \nabla u \cdot \nabla \varphi dx \\
&= -\frac{1}{8\pi^2} \int_{\mathbf{R}^4} f(y) \left( \int_{\mathbf{R}^4} \frac{x - y}{|x - y|^2} \cdot \nabla \varphi(x) dx \right) dy \\
&= \frac{1}{4\pi^2} \int_{\mathbf{R}^4} f(y) \left( \int_{\mathbf{R}^4} \frac{\varphi(x)}{|x - y|^2} dx \right) dy \\
&= \frac{1}{4\pi^2} \int_{\mathbf{R}^4} \left( \int_{\mathbf{R}^4} \frac{f(y)}{|x - y|^2} dy \right) \varphi(x) dx.
\end{aligned}$$

The applications of Fubini's theorem are justified by the local integrability of $|x-y|^{-1}$ and $|x-y|^{-2}$, the local boundedness of $f$, and $f \in L^1(\mathbf{R}^4)$. Finally, the function

$$x \mapsto \int_{\mathbf{R}^4} \frac{f(y)}{|x-y|^2} dy$$

is continuous. This follows by splitting the integral into a bounded neighbourhood of $x$ and its complement: on the former, one uses the continuity of translations in $L^1$ for a suitably truncated kernel $|z|^{-2}$, while on the latter, one applies the dominated convergence theorem. Thus the distributional identity also holds pointwise wherever $u \in C^2$. □

### 3.2. Properties of normal solutions.

We keep using the notation $f = Ke^{4u} \geq 0$ and assume that $u$ is normal to (1.6), namely $u \in C^4(\mathbf{R}^4)$ and $u$ solves (3.1). Recall $\Lambda = \int_{\mathbf{R}^4} f dx < +\infty$. Our next result is the asymptotic behavior of solutions near infinity.

**Lemma 3.2.** *Let $u$ be a normal solution of (1.6) in $\mathbf{R}^4$, where $K \geq 0$. Then there exists a constant $C > 0$ such that*

$$u(x) \geq -\alpha_0 \log|x| - C \quad \textit{for } |x| \geq 1.$$

*In particular,*

$$\liminf_{|x| \to +\infty} \frac{u(x)}{\log|x|} \geq -\alpha_0.$$

*Proof.* By the normality of $u$, we have

$$u(x) = \frac{1}{8\pi^2} \int_{\mathbf{R}^4} \log \frac{|y|}{|x-y|} f(y) dy + \text{const},$$

where

$$\int_{\mathbf{R}^4} f(y) dy = 8\pi^2 \alpha_0.$$

and $\alpha_0$ is given in (1.8). For $|x| \geq 1$, the triangle inequality gives

$$|x-y| \leq |x| + |y| \leq |x|(1+|y|).$$

Consequently,

$$\log \frac{|y|}{|x-y|} \geq -\log|x| + \log \frac{|y|}{1+|y|}.$$

Integrating this inequality against $f(y)dy$, we obtain

$$u(x) \geq -\alpha_0 \log|x| + \frac{1}{8\pi^2} \int_{\mathbf{R}^4} \log \frac{|y|}{1+|y|} f(y) dy + \text{const}.$$

The last integral is finite because near the origin, $f$ is locally bounded and $\log|y|$ is locally integrable, while at infinity $\log(|y|/(1+|y|))$ is bounded and $f \in L^1(\mathbf{R}^4)$. The desired estimate follows. □

The following result appears in [**LWX25**, Eq. (4.3)], we include a proof for completeness.

**Lemma 3.3.** *Let $u$ be a normal solution of (1.6). Then*

$$-\Delta u > \frac{2}{\alpha_0} |\nabla u|^2 \quad \textit{in } \mathbf{R}^4. \tag{3.2}$$

*Proof.* The result follows directly from the logarithmic integral representation of normal solutions, see, e.g. [**LWX25**, Section 2], and the Cauchy–Schwarz inequality. Indeed, let $f = Ke^{4u}$ and recall that $\Lambda = \int_{\mathbf{R}^4} f\,dx = 8\pi^2\alpha_0$. By Lemma 3.1, we have

$$-\Delta u(x) = \frac{1}{4\pi^2} \int_{\mathbf{R}^4} \frac{f(y)}{|x-y|^2}\,dy$$

and

$$|\nabla u(x)| \leq \frac{1}{8\pi^2} \int_{\mathbf{R}^4} \frac{f(y)}{|x-y|}\,dy.$$

The Cauchy–Schwarz inequality therefore gives

$$|\nabla u(x)|^2 \leq \frac{\Lambda}{64\pi^4} \int_{\mathbf{R}^4} \frac{f(y)}{|x-y|^2}\,dy = \frac{\alpha_0}{2}(-\Delta u(x)).$$

To see that the inequality is strict, define the probability measure

$$d\mu(y) = \frac{f(y)}{\Lambda}\,dy$$

and set

$$X_x(y) = \frac{x-y}{|x-y|^2}.$$

The above integral representations yield

$$-\Delta u(x) - \frac{2}{\alpha_0}|\nabla u(x)|^2 = \frac{\Lambda}{4\pi^2}\Big( \int_{\mathbf{R}^4} |X_x|^2 d\mu - \Big| \int_{\mathbf{R}^4} X_x d\mu \Big|^2 \Big).$$

Equivalently,

$$-\Delta u(x) - \frac{2}{\alpha_0}|\nabla u(x)|^2 = \frac{\Lambda}{4\pi^2} \int_{\mathbf{R}^4} \Big| X_x - \int_{\mathbf{R}^4} X_x d\mu \Big|^2 d\mu.$$

Since $\mu$ is a nonzero absolutely continuous probability measure and the map $y \mapsto X_x(y)$ is injective on $\mathbf{R}^4 \setminus \{x\}$, the vector field $X_x$ cannot be constant $\mu$-almost everywhere. Hence, the last integral is strictly positive, which proves (3.2). □

3.3. **Proof of Theorem 1.2.** We prove Theorem 1.2 in this subsection. Our approach is based on Bernstein-type argument in the same fashion of what we have done in [**NN26a, NN26b**]. To this purpose, for $\alpha, \beta > 0$ to be specified later, we first define

$$W = \Delta u + \alpha|\nabla u|^2 + \beta\sqrt{K}e^{2u}.$$

To apply the maximum principle, we consider the weighted quantity

$$\widehat{W} = e^{-\alpha u}W.$$

To prove Theorem 1.2, we need some auxiliary results.

**Lemma 3.4.** *Assume that* $\alpha \leq 2/\alpha_0$. *Then*

$$W < \beta\sqrt{K}e^{2u} \quad \textit{in } \mathbf{R}^4.$$

*Proof.* By Lemma 3.3, we have

$$\Delta u + \alpha|\nabla u|^2 \leq \Delta u + \frac{2}{\alpha_0}|\nabla u|^2 < 0.$$

The assertion follows immediately. □

**Proposition 3.5.** *Let $0 < \alpha \le 1$ and $\beta > 0$. Assume that $K \in C^2(\mathbf{R}^4 \setminus \{0\})$ and $K > 0$. In $\mathbf{R}^4 \setminus \{0\}$, we have*

$$e^{\alpha u} \Delta \widehat{W} \ge Q + W\Big(2\beta\sqrt{K}e^{2u} - \frac{\alpha}{2}W\Big), \tag{3.3}$$

*where*

$$\begin{aligned} Q = &\Big(1 + \frac{\alpha\beta^2}{2} - 2\beta^2\Big)Ke^{4u} \\ &+ \beta e^{2u}\Big[2(1-\alpha)(2-\alpha)\sqrt{K}|\nabla u|^2 + 2(2-\alpha)\nabla\sqrt{K}\cdot\nabla u + \Delta\sqrt{K}\Big]. \end{aligned}$$

*Moreover, if*

$$\beta = \sqrt{\frac{2}{4-\alpha}},$$

*then $Q \ge 0$ under either of the following conditions:*

(1) *$\alpha = 1$ and $K$ is constant;*

(2) *$0 < \alpha < 1$ and $K^{-\theta}$ is superharmonic in $\mathbf{R}^4 \setminus \{0\}$, where*

$$\theta = \frac{\alpha}{4(1-\alpha)}.$$

*Proof.* We first note that

$$\nabla\big(\sqrt{K}e^{2u}\big) = e^{2u}\big(\nabla\sqrt{K} + 2\sqrt{K}\nabla u\big)$$

and

$$\Delta\big(\sqrt{K}e^{2u}\big) = e^{2u}\Big[\Delta\sqrt{K} + 4\nabla\sqrt{K}\cdot\nabla u + \sqrt{K}\big(4|\nabla u|^2 + 2\Delta u\big)\Big]. \tag{3.4}$$

By Bochner's formula,

$$\Delta|\nabla u|^2 = 2|D^2u|^2 + 2\nabla u\cdot\nabla\Delta u.$$

Differentiating the definition of $W$, we obtain

$$\nabla\Delta u = \nabla W - 2\alpha D^2u\nabla u - \beta\nabla\big(\sqrt{K}e^{2u}\big).$$

Consequently,

$$\begin{aligned} \Delta W - 2\alpha\nabla u\cdot\nabla W = &Ke^{4u} + 2\alpha\big|D^2u - \alpha\nabla u\otimes\nabla u\big|^2 - 2\alpha^3|\nabla u|^4 \\ &+ \beta e^{2u}\big[\Delta\sqrt{K} + 2(2-\alpha)\nabla\sqrt{K}\cdot\nabla u + 4(1-\alpha)\sqrt{K}|\nabla u|^2 + 2\sqrt{K}\Delta u\big]. \end{aligned}$$

In dimension four, for any symmetric matrix $M$,

$$|M|^2 = \frac{1}{4}(\mathrm{tr}(M))^2 + |M^\circ|^2,$$

where $M^\circ = M - \frac{1}{4}(\mathrm{tr}(M))I$ is its trace-free part. Applying this identity to $D^2u - \alpha\nabla u\otimes\nabla u$, and using

$$\Delta u = W - \alpha|\nabla u|^2 - \beta\sqrt{K}e^{2u},$$

a direct expansion gives the exact identity

$$\begin{aligned} \Delta W - 2\alpha\nabla u\cdot\nabla W = &Q + W\Big[\frac{\alpha}{2}W - 2\alpha^2|\nabla u|^2 + (2-\alpha)\beta\sqrt{K}e^{2u}\Big] \\ &+ 2\alpha\Big|\big(D^2u - \alpha\nabla u\otimes\nabla u\big)^\circ\Big|^2. \end{aligned} \tag{3.5}$$

On the other hand, differentiating $\widehat{W} = e^{-\alpha u}W$ yields

$$e^{\alpha u}\Delta\widehat{W} = \Delta W - 2\alpha\nabla u\cdot\nabla W + \big(\alpha^2|\nabla u|^2 - \alpha\Delta u\big)W.$$

Substituting once more

$$\Delta u = W - \alpha|\nabla u|^2 - \beta\sqrt{K}e^{2u},$$

and combining with (3.5), we arrive at

$$e^{\alpha u}\Delta\widehat{W} = Q + W\left(2\beta\sqrt{K}e^{2u} - \frac{\alpha}{2}W\right) + 2\alpha\left|\left(D^2u - \alpha\nabla u\otimes\nabla u\right)^{\circ}\right|^2. \tag{3.6}$$

This proves (3.3). It remains to verify the nonnegativity of $Q$. For $\beta = \sqrt{2/(4-\alpha)}$, the coefficient of $Ke^{4u}$ vanishes. If $\alpha = 1$ and $K$ is constant, the remaining terms also vanish. Suppose now that $0 < \alpha < 1$, and set

$$\kappa = \frac{2-\alpha}{2(1-\alpha)}.$$

Completing the square, we have

$$\begin{aligned}
2(1-\alpha)(2-\alpha)&\sqrt{K}|\nabla u|^2 + 2(2-\alpha)\nabla\sqrt{K}\cdot\nabla u + \Delta\sqrt{K} \\
=&2(1-\alpha)(2-\alpha)\sqrt{K}\left|\nabla u + \frac{\nabla\sqrt{K}}{2(1-\alpha)\sqrt{K}}\right|^2 + \Delta\sqrt{K} - \frac{\kappa}{\sqrt{K}}|\nabla\sqrt{K}|^2.
\end{aligned}$$

Thus the expression in brackets is nonnegative whenever

$$\sqrt{K}\Delta\sqrt{K} \geq \kappa|\nabla\sqrt{K}|^2.$$

Since

$$1 - \kappa = -\frac{\alpha}{2(1-\alpha)} < 0$$

and

$$\Delta\left((\sqrt{K})^{1-\kappa}\right) = (1-\kappa)(\sqrt{K})^{-\kappa-1}\left(\sqrt{K}\Delta\sqrt{K} - \kappa|\nabla\sqrt{K}|^2\right),$$

this condition is equivalent to the superharmonicity of

$$(\sqrt{K})^{1-\kappa} = K^{-\theta}, \quad \theta = \frac{\alpha}{4(1-\alpha)}.$$

Hence $Q \geq 0$, as asserted. $\square$

We are now in position to prove Theorem 1.2. For convenience, set

$$\Psi = (\widehat{W})^+.$$

We first show that $\Psi$ is a nonnegative subharmonic function in $\mathbf{R}^4$. Recall that $\widehat{W} = e^{-\alpha u}W$, so that $\{\widehat{W} > 0\} = \{W > 0\}$. On this set, thanks to Lemma 3.4, we quickly have

$$2\beta\sqrt{K}e^{2u} - \frac{\alpha}{2}W > \left(2 - \frac{\alpha}{2}\right)W > 0,$$

where we have used $\alpha \leq 1$. Consequently,

$$\Delta\widehat{W} \geq 0 \quad \text{in } \{\widehat{W} > 0\}.$$

By Kato’s inequality for the positive part, we obtain

$$\Delta\Psi \geq \mathbf{1}_{\{\widehat{W}>0\}}\Delta\widehat{W} \geq 0 \quad \text{in } \mathcal{D}'(\mathbf{R}^4 \setminus \{0\}).$$

We now examine the behavior at the origin. If $K(0) = 0$, then Lemma 3.3, together with $\alpha \leq 2/\alpha_0$, gives

$$W(0) = \Delta u(0) + \alpha|\nabla u(0)|^2 < 0.$$

By continuity, $W < 0$ in a neighborhood of the origin. Hence, by definition $\Psi = 0$ in that neighborhood, and the preceding distributional inequality, which is already holds away from the origin, extends across the origin. If instead $K(0) > 0$ and $K \in C^2(\mathbf{R}^4)$, then Proposition 3.5 and the corresponding differential inequality extend to the origin as well. Applying Kato's inequality again, we conclude that

$$\Delta \Psi \geq 0 \quad \text{in } \mathcal{D}'(\mathbf{R}^4).$$

Thus, $\Psi$ is a nonnegative subharmonic function in $\mathbf{R}^4$. We next establish a weighted $L^2$-estimate for $\Psi$. By Lemma 3.4, we have

$$0 \leq \Psi = e^{-\alpha u} W^+ \leq \beta \sqrt{K} e^{(2-\alpha)u}.$$

It follows that

$$\Psi^2 \leq \beta^2 e^{-2\alpha u} f.$$

Moreover, the lower bound in Lemma 3.2 yields

$$u(x) \geq -\alpha_0 \log|x| - C \quad \text{for } |x| \geq 1.$$

Therefore,

$$e^{-2\alpha u(x)} \leq C|x|^{2\alpha\alpha_0} \quad \text{for } |x| \geq 1.$$

Since $u$ is continuous, the same estimate, after enlarging the constant, holds globally in the form

$$e^{-2\alpha u(x)} \leq C(1+|x|)^k, \quad k = 2\alpha\alpha_0 \leq 4.$$

Consequently,

$$0 \leq \Psi^2(x) \leq C(1+|x|)^k f(x). \tag{3.7}$$

Fix $x_0 \in \mathbf{R}^4$. Since $\Psi$ is nonnegative and subharmonic, the mean-value inequality and Jensen's inequality give

$$\Psi(x_0)^2 \leq \left( ⨍_{B_R(x_0)} \Psi dx \right)^2 \leq ⨍_{B_R(x_0)} \Psi^2 dx \leq \frac{C}{R^4} \int_{B_{2R}} (1+|x|)^k f(x) dx, \tag{3.8}$$

where $R \geq \max\{1, |x_0|\}$ is arbitrary. In the last inequality, we have used $B_R(x_0) \subset B_{2R}$. We now show that the last expression tends to zero as $R \to +\infty$. If $k < 4$, then, for $R \geq 1$,

$$\frac{1}{R^4} \int_{B_{2R}} (1+|x|)^k f(x) dx \leq \frac{(1+2R)^k}{R^4} \int_{\mathbf{R}^4} f(x) dx \leq C \Lambda R^{k-4} \to 0$$

It remains to consider the borderline case $k = 4$. Fix $M > 1$ and take $R \geq \max\{1, M\}$. Splitting the integral into the regions $B_M$ and $B_{2R} \setminus B_M$, we obtain

$$\begin{aligned}
\frac{1}{R^4} \int_{B_{2R}} (1+|x|)^4 f(x) dx &\leq \frac{1}{R^4} \int_{B_M} (1+|x|)^4 f(x) dx + \frac{1}{R^4} \int_{B_{2R} \setminus B_M} (1+|x|)^4 f(x) dx \\
&\leq \frac{1}{R^4} \int_{B_M} (1+|x|)^4 f(x) dx + 81 \int_{\mathbf{R}^4 \setminus B_M} f(x) dx.
\end{aligned}$$

For each fixed $M$, the first term tends to zero as $R \to +\infty$. Hence

$$\limsup_{R \to +\infty} \frac{1}{R^4} \int_{B_{2R}} (1+|x|)^4 f(x) dx \leq 81 \int_{\mathbf{R}^4 \setminus B_M} f(x) dx.$$

Since $f \in L^1(\mathbf{R}^4)$, the right-hand side tends to zero as $M \to +\infty$. Thus

$$\frac{1}{R^4} \int_{B_{2R}} (1+|x|)^4 f(x) dx \to 0.$$

In either case, letting $R \to +\infty$ in (3.8) gives $\Psi(x_0) = 0$. Since $x_0 \in \mathbf{R}^4$ was arbitrary, we conclude that $\Psi \equiv 0$ in $\mathbf{R}^4$. Therefore, $\widehat{W} \leq 0$, and, since $e^{-\alpha u} > 0$, this is equivalent to $W \leq 0$ in $\mathbf{R}^4$. The proof is complete.

### 3.4. Application to the Hénon–Liouville equation: proof of Corollary 1.3.

In this section, we prove FWX type estimate for solutions to the Hénon–Liouville equation (1.3). Our starting point is the following improvement of Lemma 3.2.

**Lemma 3.6.** *Let $u$ be a normal solution of (1.3) in $\mathbf{R}^4$. Then $\alpha_0 = 2 + \sigma/2$ and*

$$u(x) = -\alpha_0 \log|x| + o(\log|x|) \quad \text{as } |x| \to +\infty.$$

*Moreover, there holds*

$$|x|^\sigma e^{4u(x)} \leq C|x|^{-7-\sigma} \quad \text{for } |x| \geq 1.$$

*Proof.* We normalize

$$\widetilde{u} = u - \frac{1}{4}\log 6, \quad \widetilde{\Lambda} = \int_{\mathbf{R}^4} |x|^\sigma e^{4\widetilde{u}}\, dx = \frac{\Lambda}{6}.$$

Then, $\widetilde{u}$ satisfies

$$\Delta^2 \widetilde{u} = 6|x|^{4\gamma} e^{4\widetilde{u}}, \quad \gamma = \frac{\sigma}{4} > -1,$$

and

$$\int_{\mathbf{R}^4} |x|^{4\gamma} e^{4\widetilde{u}}\, dx = \frac{\Lambda}{6} < +\infty.$$

By the normality of $u$, we have

$$\begin{aligned}
\widetilde{u}(x) &= \frac{1}{8\pi^2} \int_{\mathbf{R}^4} \log\frac{|y|}{|x-y|} |y|^\sigma e^{4u(y)}\, dy + \text{const} \\
&= \frac{3}{4\pi^2} \int_{\mathbf{R}^4} \log\frac{|y|}{|x-y|} |y|^{4\gamma} e^{4\widetilde{u}(y)}\, dy + \text{const}.
\end{aligned}$$

On the other hand, [**AWZ22**, Theorem 2.10] yields, after an orthogonal transformation,

$$\widetilde{u}(x) = \frac{3}{4\pi^2} \int_{\mathbf{R}^4} \log\frac{|y|}{|x-y|} |y|^{4\gamma} e^{4\widetilde{u}(y)}\, dy - \sum_{j=1}^{4} a_j (x_j - x_j^0)^2 + \text{const},$$

where $a_j \geq 0$ and $x_j^0 \in \mathbf{R}$. Comparing the two representations, we conclude that $a_j = 0$ for all $1 \leq j \leq 4$. Consequently, the asymptotic expansion in [**AWZ22**, Theorem 2.10] gives

$$\widetilde{u}(x) = -2(1+\gamma)\log|x| + o(\log|x|) \quad \text{as } |x| \to +\infty.$$

In particular, $\widetilde{u}(x) = o(|x|^2)$ as $|x| \to +\infty$. We may therefore apply [**AWZ22**, Theorem 1.3(i)] to obtain

$$\int_{\mathbf{R}^4} |x|^{4\gamma} e^{4\widetilde{u}}\, dx = \frac{8}{3}\pi^2 (1+\gamma).$$

Recalling that $\Lambda = 8\pi^2 \alpha_0$, we arrive at

$$\alpha_0 = \frac{1}{8\pi^2} \int_{\mathbf{R}^4} |x|^\sigma e^{4u}\, dx = \frac{3}{4\pi^2} \int_{\mathbf{R}^4} |x|^{4\gamma} e^{4\widetilde{u}}\, dx = 2(1+\gamma) = 2 + \frac{\sigma}{2}.$$

Since $\widetilde{u} - u$ is constant, we obtain

$$u(x) = -\alpha_0 \log|x| + o(\log|x|) \quad \text{as } |x| \to +\infty.$$

In particular, there is $C > 0$ such that

$$u(x) \leq -\alpha_0 \log|x| + \frac{1}{4}\log|x| + C \quad \text{for } |x| \geq 1,$$

and therefore

$$|x|^\sigma e^{4u(x)} \leq C|x|^{\sigma - 4\alpha_0 + 1} = C|x|^{-7-\sigma}, \quad |x| \geq 1.$$

This completes the present proof. □

Then, we can characterize the normality of solutions.

**Proposition 3.7.** *Let $\sigma \geq 0$ and let $u$ solve (1.3) in $\mathbf{R}^4$ with $\Lambda < +\infty$. The following statements are equivalent:*

(a) *$u$ is normal.*
(b) *$\Delta u(x) \to 0$ as $|x| \to +\infty$.*
(c) *$\liminf_{|x| \to +\infty} |\Delta u(x)| = 0$.*
(d) *$u(x) \geq -C \log(2 + |x|)$ for some $C > 0$.*
(e) *$\overline{u}(r) = o(r^2)$ as $r \to +\infty$.*

*Proof.* By the structure theorem [**HMM21**], every solution with $\Lambda < +\infty$ has the decomposition

$$u = v + p,$$

where

$$v(x) = \frac{1}{8\pi^2} \int_{\mathbf{R}^4} \log \frac{|y|}{|x-y|} f(y) dy + \text{const}, \quad f = |x|^\sigma e^{4u},$$

and $p$ is a polynomial of degree at most 2, which is bounded from above. Consequently, $p$ has the form

$$p(x) = -(x - x_0)^T A (x - x_0) + c,$$

where $A$ is a symmetric positive semidefinite matrix.

**Proof of (a)⇔(b)⇔(c).** Applying Lemma 3.1 to the potential $v$ and using $-\Delta p = 2\mathrm{tr}(A)$, we obtain

$$-\Delta u(x) = 2\,\mathrm{tr}(A) + \frac{1}{4\pi^2} \int_{\mathbf{R}^4} \frac{f(y)}{|x-y|^2} dy.$$

Recall the following formula in $\mathbf{R}^4$

$$⨍_{\partial B_r} \frac{dS_x}{|x-y|^2} = \min\left\{r^{-2}, |y|^{-2}\right\} \leq r^{-2}, \tag{3.9}$$

see [**LL01**, Section 9.7]. Taking spherical means in the above representation, we obtain

$$2\,\mathrm{tr}(A) \leq \inf_{|x|=r} (-\Delta u(x)) \leq ⨍_{\partial B_r} (-\Delta u) dS \leq 2\,\mathrm{tr}(A) + \frac{\Lambda}{4\pi^2 r^2}.$$

It follows that

$$\liminf_{|x| \to +\infty} (-\Delta u(x)) = 2\,\mathrm{tr}\,A.$$

In particular, since $-\Delta u \geq 0$, condition (c) is equivalent to $\mathrm{tr}\,A = 0$, which, by the positive semidefiniteness of $A$, is equivalent to $A = 0$. Thus (c) is equivalent to (a).

Now assume (a). By Lemma 3.6, there exists $\delta > 0$ such that

$$f(y) \leq C|y|^{-4-\delta}, \quad |y| \geq 1.$$

For sufficiently large $|x|$, splitting the potential integral into the regions $|x-y| \geq |x|/4$ and $|x-y| < |x|/4$, we have

$$\int_{\mathbf{R}^4} \frac{f(y)}{|x-y|^2} dy \leq \frac{16\Lambda}{|x|^2} + C|x|^{-4-\delta} \int_{B_{|x|/4}(x)} \frac{dy}{|x-y|^2} \leq C|x|^{-2} + C|x|^{-2-\delta} \to 0.$$

Hence (b) holds. Finally, (b) clearly implies (c).

**Proof of (a)$\Leftrightarrow$(d)$\Leftrightarrow$(e).** If (a) holds, Lemma 3.6 gives

$$u(x) = -\alpha_0 \log|x| + o(\log|x|),$$

which immediately implies (d).

Next, we show that (d) implies (e). Since $\Delta \log|x-y| = 2|x-y|^{-2} > 0$ in $\mathbf{R}^4$, the sub-mean value inequality gives

$$⨍_{\partial B_r} \log|x-y| dS_x \geq \log|y|.$$

Consequently, the representation of $v$ yields

$$\overline{v}(r) = C_0 - \frac{1}{8\pi^2} \int_{\mathbf{R}^4} f(y) \left[ ⨍_{\partial B_r} \log \frac{|x-y|}{|y|} dS_x \right] dy \leq C_0.$$

On the other hand, the lower bound in (d) implies

$$\overline{u}(r) \geq -C \log(2+r).$$

Since $\overline{p}(r) \leq C_1$ and $\overline{v}(r) \leq C_0$, we also have $\overline{u}(r) \leq C_2$. Therefore,

$$-C \log(2+r) \leq \overline{u}(r) \leq C_2,$$

which proves $\overline{u}(r) = o(r^2)$.

Finally, suppose that (e) holds. Since

$$⨍_{\partial B_r} x^T A x \, dS = \frac{\operatorname{tr}(A)}{4} r^2$$

and $⨍_{\partial B_r} x \, dS = 0$, we have

$$\overline{p}(r) = -\frac{\operatorname{tr}(A)}{4} r^2 - x_0^T A x_0 + c.$$

Together with $\overline{v}(r) \leq C_0$, we know that

$$\overline{u}(r) \leq C_0 - \frac{\operatorname{tr}(A)}{4} r^2 + C_3.$$

Fix $\varepsilon > 0$. By (e), $\overline{u}(r) \geq -\varepsilon r^2$ for $r$ large, hence

$$\frac{\operatorname{tr}(A)}{4} \leq \varepsilon + \frac{C_0 + C_3}{r^2}.$$

Letting $r \to +\infty$ and then $\varepsilon \to 0$ gives $\operatorname{tr}(A) \leq 0$.As $A$ is positive semidefinite, there holds $A = 0$. Thus, $p$ is constant and $u$ is normal. This completes the proof of the equivalence. $\square$

By Lemma 3.6 we have

$$\alpha_0 = 2 + \frac{\sigma}{2}, \quad \Lambda = 8\pi^2 \alpha_0 = 4\pi^2(4+\sigma).$$

We apply Theorem 1.2 with

$$\alpha = \frac{2}{\alpha_0} = \frac{4}{4+\sigma}, \quad \beta = \sqrt{\frac{2}{4-\alpha}} = \sqrt{\frac{4+\sigma}{2(3+\sigma)}}.$$

Clearly, $\alpha \in (0,1]$ and $\alpha = 2/\alpha_0$. We verify the assumptions of Theorem 1.2. If $\sigma = 0$, then $\alpha = 1$ and $K \equiv 1$, so (H) holds. If $\sigma > 0$, then $\alpha < 1$ and

$$\theta = \frac{\alpha}{4(1-\alpha)} = \frac{1}{\sigma}.$$

Consequently,

$$K^{-\theta} = |x|^{-1}, \quad \Delta |x|^{-1} = -|x|^{-3} < 0 \quad \text{in } \mathbf{R}^4 \setminus \{0\},$$

so (H) again holds. Theorem 1.2 now yields

$$\Delta u + \alpha|\nabla u|^2 + \beta\sqrt{K}e^{2u} \leq 0 \quad \text{in } \mathbf{R}^4.$$

Substituting $K = |x|^\sigma$ and the above values of $\alpha$ and $\beta$, we obtain (1.10). We next show that the coefficient $4/(4+\sigma)$ is optimal. Let $c > 0$ and $w \geq 0$ be such that

$$-\Delta u \geq c|\nabla u|^2 + w \quad \text{in } \mathbf{R}^4,$$

we claim that $c \leq 4/(4+\sigma)$. Since $w \geq 0$, we have $-\Delta u \geq c|\nabla u|^2$, hence the function $\varphi = e^{cu} > 0$ satisfies

$$\Delta\varphi = c\varphi\left(\Delta u + c|\nabla u|^2\right) \leq 0 \quad \text{in } \mathbf{R}^4,$$

namely $\varphi$ is superharmonic in $\mathbf{R}^4$. Let

$$m = \min_{|x|=1} \varphi > 0.$$

For $R > 1$, the function $\varphi - m|x|^{-2}$ is superharmonic in $\{1 < |x| < R\}$, non-negative on $\{|x| = 1\}$, and satisfies

$$\varphi - m|x|^{-2} \geq -mR^{-2} \quad \text{on } \{|x| = R\}$$

because $\varphi > 0$. By the minimum principle,

$$\varphi - m|x|^{-2} \geq -mR^{-2} \quad \text{in } \{1 < |x| < R\}.$$

Letting $R \to +\infty$ we get

$$e^{cu(x)} \geq m|x|^{-2} \quad \text{for all } |x| \geq 1.$$

On the other hand, by Lemma 3.6 we have $u(x) = -\alpha_0 \log|x| + o(\log|x|)$ as $|x| \to +\infty$. Hence, for every $\varepsilon \in (0, \alpha_0)$ there is $C_\varepsilon > 0$ such that $e^{cu(x)} \leq C_\varepsilon|x|^{-c(\alpha_0-\varepsilon)}$ for $|x| \geq 1$. Therefore, $m|x|^{-2} \leq C_\varepsilon|x|^{-c(\alpha_0-\varepsilon)}$ for all $|x| \geq 1$, which forces $c(\alpha_0 - \varepsilon) \leq 2$. Letting $\varepsilon \to 0$ we get $c\alpha_0 \leq 2$. Recalling $\alpha_0 = 2 + \sigma/2$, this means

$$c \leq \frac{2}{\alpha_0} = \frac{4}{4+\sigma}.$$

This shows that the coefficient of $|\nabla u|^2$ cannot be increased, even if the lower-order term is dropped. Finally, when $\sigma = 0$, the standard bubbles are

$$u_{\lambda,x_0}(x) = \log\frac{96^{1/4}\lambda}{1+\lambda^2|x-x_0|^2}, \quad \lambda > 0, \quad x_0 \in \mathbf{R}^4;$$

see [**Lin98, Xu05**]. A direct computation gives

$$-\Delta u_{\lambda,x_0} = \frac{4\lambda^2(2+\lambda^2|x-x_0|^2)}{(1+\lambda^2|x-x_0|^2)^2},$$

whereas

$$|\nabla u_{\lambda,x_0}|^2 + \sqrt{\frac{2}{3}}\,e^{2u_{\lambda,x_0}} = \frac{4\lambda^2(2+\lambda^2|x-x_0|^2)}{(1+\lambda^2|x-x_0|^2)^2}.$$

Thus equality holds identically for the standard bubbles.

## 4. Modica-type estimate in dimension $n = 4$: proof of Theorem 1.4

In this section, we prove Modica-type estimate for solutions to the weighted Liouville equation (1.6). As always, set

$$v = \Delta u + \frac{1}{\sqrt{2}} \sqrt{K} e^{2u}.$$

We first show that $v^+$ is subharmonic in $\mathbf{R}^4$. By the exact identity (3.4), we have

$$
\begin{aligned}
\Delta v - \sqrt{2}\sqrt{K} e^{2u} v &= \Delta^2 u + \frac{1}{\sqrt{2}} \Delta(\sqrt{K} e^{2u}) - \sqrt{2}\sqrt{K} e^{2u} v \\
&= K e^{4u} + \frac{1}{\sqrt{2}} e^{2u} \Big[ \Delta \sqrt{K} + 4 \nabla \sqrt{K} \cdot \nabla u + \sqrt{K} \big( 4 |\nabla u|^2 + 2 \Delta u \big) \Big] \\
&\quad - \sqrt{2}\sqrt{K} e^{2u} \Big( \Delta u + \frac{1}{\sqrt{2}} \sqrt{K} e^{2u} \Big) \\
&= \frac{\sqrt{K} e^{2u}}{\sqrt{2}} \left[ \frac{1}{2} \Delta \log K + 4 \Big| \nabla u + \frac{1}{4} \nabla \log K \Big|^2 \right] \geq 0
\end{aligned}
\tag{4.1}
$$

in $\mathbf{R}^4 \setminus \{0\}$. In particular, $\Delta v \geq \sqrt{2}\sqrt{K} e^{2u} v \geq 0$ on the set $\{v > 0\}$. It follows from Kato's inequality for the positive part that

$$\Delta v^+ \geq \mathbf{1}_{\{v>0\}} \Delta v \geq 0 \quad \text{in } \mathcal{D}'(\mathbf{R}^4 \setminus \{0\}).$$

We now consider the behavior at the origin. If $K(0) = 0$, then $v(0) = \Delta u(0) < 0$, and hence, by continuity, we know that $\Delta v^+ \geq 0$ in $\mathcal{D}'(\mathbf{R}^4)$. If instead $K(0) > 0$ and $K \in C^2(\mathbf{R}^4)$, then $K$ is positive throughout $\mathbf{R}^4$. In this case, $\log K$ is of class $C^2$ in $\mathbf{R}^4$, and the subharmonicity of $\log K$ extends to the origin by continuity. Consequently, the above differential inequality holds throughout $\mathbf{R}^4$. Therefore, in either case, $v^+$ is a nonnegative subharmonic function in $\mathbf{R}^4$. On the other hand, since $\Delta u < 0$, see Lemma 3.1, we have

$$0 \leq v^+ \leq \frac{1}{\sqrt{2}} \sqrt{K} e^{2u}.$$

Using the normality of $u$, we obtain

$$\int_{\mathbf{R}^4} (v^+)^2 dx \leq \frac{1}{2} \int_{\mathbf{R}^4} K e^{4u} dx = \frac{\Lambda}{2} < \infty.$$

We now apply the mean-value inequality. For any fixed $x_0 \in \mathbf{R}^4$ and $R > 0$, the subharmonicity of $v^+$ and Jensen's inequality yield

$$(v^+(x_0))^2 \leq \left( ⨍_{B_R(x_0)} v^+ dx \right)^2 \leq ⨍_{B_R(x_0)} (v^+)^2 dx \leq \frac{1}{|B_R|} \int_{\mathbf{R}^4} (v^+)^2 dx \leq \frac{C\Lambda}{R^4}.$$

Letting $R \to +\infty$, we conclude that $v^+(x_0) = 0$. Since $x_0$ is arbitrary, this proves $v \leq 0$ in $\mathbf{R}^4$. It remains to establish the strict inequality. Suppose, by contradiction, that $v(x^*) = 0$ at some point $x^* \in \mathbf{R}^4$. If $K(0) = 0$, then $x^* \neq 0$, since $v(0) < 0$. If $K(0) > 0$, the differential inequality above holds throughout $\mathbf{R}^4$. Thus, in either case, the strong maximum principle applied to

$$\Big( \Delta - \sqrt{2}\sqrt{K} e^{2u} \Big) v \geq 0$$

and $v \leq 0$ implies that $v$ is identically zero in $\mathbf{R}^4 \setminus \{0\}$ when $K(0) = 0$, or in $\mathbf{R}^4$ when $K(0) > 0$. Substituting $v \equiv 0$ into (4.1), we obtain

$$\frac{1}{2} \Delta \log K + 4 \Big| \nabla u + \frac{1}{4} \nabla \log K \Big|^2 = 0$$

throughout the corresponding domain. Since both terms are nonnegative, it follows that

$$\nabla u + \frac{1}{4} \nabla \log K = 0.$$

Consequently,

$$\nabla \log(K e^{4u}) = \nabla \log K + 4 \nabla u = 0.$$

As $\mathbf{R}^4 \setminus \{0\}$ is connected, $K e^{4u}$ must be a positive constant there. This contradicts the finite total curvature condition $\Lambda < +\infty$. Therefore, $v$ cannot vanish at any point, and we conclude that

$$\Delta u + \frac{1}{\sqrt{2}} \sqrt{K} e^{2u} < 0 \quad \text{in } \mathbf{R}^4.$$

The proof is complete.

*Remark* 4.1. For $K = |x|^\sigma$ with $\sigma \geq 0$, the function $\log K = \sigma \log |x|$ is subharmonic in $\mathbf{R}^4$, so Theorem 1.4 recovers Theorem 1.1 for normal solutions with a simpler proof. Note, however, that Theorem 1.1 holds for all solutions.

## Ethical statements

**Data availability.** Data sharing is not applicable to this article as no dataset was generated or analysed during the current study.

**Conflict of interest.** The authors declare that there is no conflict of interest.

## Acknowledgments

The authors would like to acknowledge AI-assisted tools used for brainstorming and manuscript editing. All mathematical arguments and proofs in the final manuscript were checked by the authors. The authors take full responsibility for conclusions in this paper. This research is funded by VNU University of Science under project number TN.26.24 and by the Vietnam Ministry of Education and Training (MOET) under grant number B2026-CTT-05.

(Q.A. Ngô) University of Science, Vietnam National University, Hanoi, Vietnam, ORCID iD: 0000-0002-3550-9689

*Email address*: nqanh@vnu.edu.vn

(N.T. Trung) University of Science, Vietnam National University, Hanoi, Vietnam

*Email address*: trungisp58@gmail.com